\documentclass[11pt]{amsart}
\calclayout
\usepackage{amssymb,microtype}
\usepackage[hidelinks]{hyperref}
\newtheorem{thm}{Theorem}[section]
\newtheorem{lem}[thm]{Lemma}
\newtheorem{cor}[thm]{Corollary}
\theoremstyle{definition}
\newtheorem{examplebody}[thm]{Example}
\newenvironment{ex}{\begin{examplebody}}%
  {\unskip\nobreak\hfill\penalty50\hskip1em\null\nobreak\hfill
   \mbox{$\lozenge$}\end{examplebody}}
\theoremstyle{plain}
\newtheorem*{levelclaim}{Claim}
\newcommand{\W}{\mathcal W}
\newcommand{\ord}{\preceq}
\newcommand{\rev}{^{\mathrm{rev}}}
\title[Log-concavity for two-boundary parking functions]{Log-concavity for\\ two-boundary parking functions}
\author{Mikl\'os B\'ona}
\date{}
\begin{document}
\begin{abstract}
Kung, Sun, and Yan studied parking functions for which each entry
of the weakly increasing rearrangement has a prescribed lower and
upper bound. We prove that, for any two such boundaries, the numbers
of these parking functions counted by the sum of their entries form
a log-concave sequence. In particular, this holds for all $u$-parking
functions. Our elementary proof proceeds by simultaneous induction
on the size of the alphabet.
\end{abstract}
\maketitle
\raggedbottom

\section{Introduction}
A parking function of length $n$ is a word $a_1a_2\cdots a_n$ on
$[n]=\{1,2,\ldots,n\}$ whose weakly increasing rearrangement
$b_1b_2\cdots b_n$ satisfies $b_i\leq i$ for all $i$. Let $A(n,k)$ be
the number of these words for which $\sum_i a_i=k$.
For a survey of parking functions, see \cite{Yan}.

The sum $S=\sum_{i=1}^n a_i$ has several important combinatorial
interpretations. In the classical parking process \cite{KonheimWeiss},
the cars arrive in order, and car~$i$ parks in the first vacant space
at or to the right of~$a_i$. If this is space~$c_i$, the car makes
$c_i-a_i$ unsuccessful attempts. Since the $c_i$ form a permutation of
$[n]$, the total number of unsuccessful attempts, or probes, is
\[
 \sum_{i=1}^n(c_i-a_i)=\binom{n+1}{2}-S.
\]
Kreweras \cite{Kreweras} gave a bijection between parking functions of
length $n$ and labeled trees on $\{0,1,\ldots,n\}$ rooted at~$0$.
This bijection takes $\binom{n+1}{2}-S$ to the number of tree inversions
(pairs of vertices $(u,v)$ with $u>v$ and $u$ an ancestor of $v$).
Atkinson and his co-authors \cite{AtkinsonBeals,AtkinsonThiyagarajah}
studied allowable pairs $(\sigma,\tau)$ of permutations of $[n]$, where
$\tau$ can be obtained from $\sigma$ by a priority queue.
Gilbey and Kalikow \cite[Theorem~5]{GilbeyKalikow} gave a bijection
between parking functions and allowable pairs under which
$\binom{n+1}{2}-S$ becomes
$\operatorname{inv}(\sigma)-\operatorname{inv}(\tau)$.
Thus, log-concavity of $A(n,k)$ is equivalent to log-concavity of the
inversion distributions on labeled trees and allowable pairs.

In a proposal to the National Science Foundation in 2000, the
present author conjectured that for fixed $n$ the sequence $A(n,k)$
is log-concave, that is,
\[
 A(n,k)^2\geq A(n,k-1)A(n,k+1).
\]
Pappe recorded this conjecture in \cite[Conjecture~1.1]{Pappe}
and proved it in \cite[Theorem~3.1]{Pappe} by applying a theorem
of Huh \cite{Huh} on the $h$-vectors of matroid independence complexes
to the dual of the graphic matroid of the complete graph $K_{n+1}$.

\subsection*{Two generalizations of parking functions}
The role of the complete graph in this proof suggests one way of
generalizing the result. Let $G$ be a connected loopless undirected
multigraph on $\{0,1,\ldots,n\}$, rooted at $0$. For $v\in D\subseteq[n]$,
let $d_D(v)$ be the number of edges from $v$ to vertices outside $D$,
counted with multiplicity. A \emph{$G$-parking function} is a word
$c_1\cdots c_n$ of nonnegative integers such that every nonempty
$D\subseteq[n]$ contains a vertex $v$ for which $c_v<d_D(v)$.
For $G=K_{n+1}$, we have $d_D(v)=n+1-|D|$. Taking $D$ to consist
of the indices of the $n+1-i$ largest entries shows that the $i$th
smallest entry must be less than $i$. Conversely, these choices of
$D$ give the most restrictive condition for each cardinality.
Thus adding one to each entry gives an ordinary parking function.
Pappe \cite[Theorem~3.3]{Pappe} proved log-concavity of the sum
distribution for $G$-parking functions by the same matroid argument.

A second way to generalize parking functions is to replace the
sequence of upper bounds $1,2,\ldots,n$ by an arbitrary weakly
increasing sequence $u=(u_1,\ldots,u_n)$ of positive integers.
A word of positive integers whose weakly increasing rearrangement
satisfies $b_i\leq u_i$ for all $i$ is called a \emph{$u$-parking function}.

How much do these two generalizations overlap? The set of
$u$-parking functions is invariant under all permutations of the
coordinates. Gaydarov and Hopkins \cite[Theorem~2.5]{GH} classified
the multigraphs whose parking functions have this property.
In our notation, after adding one to each entry of a $G$-parking
function, the possible sequences of upper bounds for $n\geq2$ are
\[
 (a,a+b,\ldots,a+(n-1)b)\quad\text{and}\quad(a,\ldots,a,2a),
\]
where $a$ and $b$ are integers with $a\geq1$ and $b\geq0$.
Here we have taken partial sums of the parameters in \cite{GH}.
For instance, the $(1,2,4)$-parking functions cannot be obtained
in this way. Thus the graphical result does not directly settle
the question for arbitrary $u$.

\subsection*{Two boundaries}
Kung, Sun, and Yan \cite{KSY} went one step further. They prescribed
lower bounds as well as upper bounds and obtained a determinantal
formula for the sum enumerator of the resulting parking functions.
Let $\ell=(\ell_1,\ldots,\ell_n)$ and $u=(u_1,\ldots,u_n)$ be weakly
increasing sequences of positive integers with $\ell_i\leq u_i$ for
all $i$. We call a word of positive integers an
\emph{$(\ell,u)$-parking function} if its weakly increasing
rearrangement satisfies
\[
 \ell_i\leq b_i\leq u_i\qquad(1\leq i\leq n).
\]
Our upper bounds are inclusive, so the corresponding strict upper
bounds in \cite{KSY} are $u_i+1$. Let $A(\ell,u,k)$ be the number
of these words whose entries sum to $k$. Our main result concerns
the coefficients of the sum enumerator studied in \cite{KSY}.

\begin{thm}\label{two}
For any two boundaries $\ell$ and $u$ as above, we have
\[
 A(\ell,u,p-1)A(\ell,u,q+1)
 \leq A(\ell,u,p)A(\ell,u,q)\qquad(p\leq q).
\]
In particular, the sequence $A(\ell,u,k)$ is log-concave in $k$.
\end{thm}

\begin{cor}\label{one}
For every weakly increasing sequence $u$ of positive integers,
the numbers of $u$-parking functions counted by the sum of their
entries form a log-concave sequence. In particular, for fixed $n$,
the sequence $A(n,k)$ is log-concave in $k$.
\end{cor}
\begin{proof}
Take $\ell=(1,\ldots,1)$ and $p=q=k$ in Theorem~\ref{two}.
For the second assertion, take $u=(1,2,\ldots,n)$.
\end{proof}

\subsection*{Counting letters above a threshold}
Our proof starts with a simple question. Among the parking functions
of a given sum, what proportion remain parking functions if we
increase the first entry by one? For ordinary parking functions
of length $n>1$, this proportion is one when the sum is $n$ and
zero when the sum is $\binom{n+1}{2}$. We will show that the
proportion decreases weakly as the sum increases, for any two
boundaries.

It will be convenient to express the two boundary conditions in
a form that allows us to vary the length of the word while keeping
the restrictions fixed.
For a word $w=w_1\cdots w_r$ on $\{0,1,\ldots,m\}$, let
\[
 N_i(w)=|\{t:w_t\geq i\}|,\qquad |w|=\sum_{t=1}^r w_t.
\]
That is, $N_i(w)$ is the number of letters in $w$ that are at least $i$.

Fix nonnegative integers $L_i$ and $U_i$ for $1\leq i\leq m$.
We call $w$ admissible if
\begin{equation}\label{bounds}
 L_i\leq N_i(w)\leq U_i\qquad(1\leq i\leq m).
\end{equation}

Fix $r$ and write $\W_s$ for the set of admissible words of length $r$ and sum
$s$, and set $f_s=|\W_s|$. We suppress the length when it is fixed.

We will prove the following equivalent form of Theorem~\ref{two}.

\begin{thm}\label{main}
For any choice of the bounds in \eqref{bounds} and any fixed $r$,
we have
\[
 f_{p-1}f_{q+1}\leq f_p f_q\qquad(p\leq q).
\]
In particular, the sequence $(f_s)_s$ is log-concave.
\end{thm}

To see how Theorem~\ref{two} follows, take $r=n$, $m=u_n-1$, and
\[
 L_i=|\{j:\ell_j>i\}|,\qquad U_i=|\{j:u_j>i\}|.
\]
For a word $a$ on $[u_n]$, subtract one from each entry to obtain $w$. Then $N_i(w)$
is the number of entries of $a$ that exceed $i$. For instance, if
$b_j>u_j$, then at least $n-j+1$ entries of $a$ exceed $u_j$,
whereas at most $n-j$ entries of $u$ do. Conversely, if $b_j\leq u_j$
for every $j$, then every index for which $b_j>i$ also satisfies
$u_j>i$. Thus the upper bounds on the $b_j$ are equivalent to the
upper bounds on the $N_i$. Applying the same argument to $\ell$ and $b$ in place of $b$ and $u$
gives the lower bounds. Hence
\[
 A(\ell,u,k)=f_{k-n},
\]
and Theorem~\ref{main} gives Theorem~\ref{two} by shifting both
indices by $n$.

\begin{ex}
Let $\ell=(1,1,3)$ and $u=(1,2,4)$. The three restrictions are
\[
 1\leq N_1\leq2,\qquad N_2=1,\qquad 0\leq N_3\leq1.
\]
Indeed, exactly one entry of the original word exceeds two, and
at least one entry is one. The possible increasing rearrangements
are $113$, $114$, $123$, and $124$. Counting their rearrangements
gives the sum enumerator $3x^5+9x^6+6x^7$.
\end{ex}

Conversely, suppose that at least one admissible word of length
$r>0$ exists. If $c_1\leq\cdots\leq c_r$ are its letters in increasing
order, then $N_i\geq L_i$ requires the last $L_i$ letters to be at
least $i$, and $N_i\leq U_i$ requires the first $\max(0,r-U_i)$
letters to be less than $i$. Taking the strongest lower and upper
bound at each position, including the alphabet bounds $0$ and $m$,
gives two weakly increasing boundaries. Adding one to each letter
and to both boundaries gives precisely the setting of Theorem~\ref{two}.
If there are no admissible words or if $r=0$, the inequality in
Theorem~\ref{main} is immediate.

Two features of this formulation will be useful. First, replacing
each letter $a$ by $m-a$ interchanges lower and upper bounds.
This will allow us to use the same argument for increasing and
decreasing the first entry. Second, when we split a word into
its large and small letters in Section~\ref{blocked}, each of the
two resulting subwords, after relabeling, satisfies restrictions
of the form \eqref{bounds} on a smaller alphabet. We can therefore
apply the induction hypothesis to both subwords.

In Section~\ref{moves} we reduce Theorem~\ref{main} to a
statement about the proportion of words whose first entry cannot
be increased. Section~\ref{tools} introduces a comparison of
sequences that allows us to vary the length of the words in
Section~\ref{length}. We complete the proof in Section~\ref{blocked}
by considering each possible first letter separately.

\section{When can the first entry be changed?}\label{moves}
Fix $r>0$. Let $u_s$ and $d_s$ count the admissible words of sum
$s$ whose first entry can be increased and decreased, respectively,
by one, preserving admissibility and staying in the alphabet. Call a
word \emph{blocked} if its first entry cannot be increased in this way,
and write $b_s=f_s-u_s$. Increasing the first entry and undoing
that change give
\begin{equation}\label{bij}
 u_s=d_{s+1}.
\end{equation}

\begin{ex}
\label{small}Take $r=3$, $m=2$, $U_1=2$, $U_2=1$, and $L_1=L_2=0$.
These are the parking functions of length three with one subtracted
from each entry. Of the six words of sum two, precisely $200$ and
$011$ are blocked. The word \(200\) is blocked since its first entry is already the largest letter of the alphabet. The word \(011\) is blocked since increasing its first entry by one would result in \(111\), violating the restriction \(N_1(w)\leq 2\).
All six words of sum three are blocked.
\end{ex}

Our aim is to prove that
\begin{equation}\label{block}
 b_p f_q\leq f_p b_q\qquad(p<q).
\end{equation}
That is, among all admissible words of a given sum, the proportion
of blocked words increases weakly with the sum. We will prove
\eqref{block} in Section~\ref{blocked}. \emph{For the moment, assume
that it holds for every choice of the bounds on our alphabet.}
Let us see why this suffices to prove Theorem \ref{main}.

We first record a fact that will be useful throughout the proof.

\begin{levelclaim}
For any fixed alphabet, bounds, and word length for which admissible
words exist, their possible sums form an interval of integers.
Moreover, for each pair of consecutive sums $s$ and $s+1$, some
admissible word of sum $s$ can be changed into one of sum $s+1$
by increasing its first entry by one.
\end{levelclaim}

\begin{proof}
Take the coordinatewise least and greatest admissible sorted words.
They exist since coordinatewise
minima and maxima preserve the restrictions on sorted words. Starting
with the least word, increase the entries to their greatest allowed
values, one unit at a time, from right to left, using the greatest
word as target. All intermediate words are sorted and admissible.
At any step we can permute the positions in both words to bring the
changed entry to the front.
\end{proof}

Consequently, every nonzero generating
polynomial counting admissible words by their sum has no internal
zeros. This applies also to the smaller alphabets used later in
the induction.

We may now assume that the class is nonempty, since otherwise
all the $f_s$ vanish. On the nonempty levels, \eqref{block} says that $b_s/f_s$ increases
weakly. Hence $u_s/f_s=1-b_s/f_s$ decreases weakly. To deal with $d_s$, we use complementation.
Since $N_i(w)\leq r$, replacing each $U_i$ by $\min(U_i,r)$
leaves the admissible words unchanged and ensures that the lower
bounds after complementation are nonnegative.
Now replace every entry $a$ by $m-a$. The resulting word
$\overline w$ satisfies
\[
 |\overline w|=rm-|w|,\qquad N_i(\overline w)=r-N_{m+1-i}(w).
\]
Thus the new bounds at $i$ are $r-U_{m+1-i}$ and $r-L_{m+1-i}$.
Decreasing the first entry of $w$ corresponds to increasing that of
$\overline w$. Since complementation also reverses the order of the
sums, applying the preceding argument to the new bounds shows that
$d_s/f_s$ increases weakly.

For consecutive nonempty levels, \eqref{bij} now gives
\begin{equation}\label{ratio}
 \frac{f_{s+1}}{f_s}=\frac{u_s/f_s}{d_{s+1}/f_{s+1}}.
\end{equation}
On the right-hand side, the numerator decreases weakly and the positive denominator increases
weakly. Thus the successive quotients decrease weakly. In particular,
if $p\leq q$ and $f_{p-1}f_{q+1}>0$, then
$f_p/f_{p-1}\geq f_{q+1}/f_q$, as desired.

\section{Our tools on sequences}\label{tools}
We will need to compare the distributions of the sums for words
of different lengths. For two finite sequences of nonnegative numbers
$A=(a_s)$ and $B=(b_s)$, extended by zeros to all integer indices,
write $A\ord B$ if
\begin{equation}\label{order}
 a_q b_p\leq a_p b_q\qquad(p<q).
\end{equation}
When $a_p,b_p>0$, the inequality in \eqref{order} is equivalent
to $a_q/a_p\leq b_q/b_p$.
For instance, \eqref{block} says that $(f_s)\ord(b_s)$.
We use cross-products rather than quotients because the sequences
being compared may have different supports. The comparison also
makes sense when one sequence is identically zero, in which case
it holds automatically.

We identify $A$ with its generating Laurent polynomial
$A(x)=\sum_s a_s x^s$. The coefficient of $x^s$ in $x^i A$ is
$a_{s-i}$.

We now define an operation on sequences that will be used repeatedly
in our proofs. For a finitely supported sequence $A=(a_s)_{s\in\mathbb Z}$,
we define its \emph{reversal} to be the sequence
\[
 A\rev=(a_{-s})_{s\in\mathbb Z}.
\]
In terms of generating Laurent polynomials, this means that
\[
 A\rev(x)=\sum_{s\in\mathbb Z}a_{-s}x^s
 =\sum_{s\in\mathbb Z}a_s x^{-s}=A(x^{-1}).
\]
Thus reversal reflects the indices about zero, and applying reversal
twice recovers the original sequence. For instance, $1+2x+x^2$ is
transformed by reversal into $1+2x^{-1}+x^{-2}$.

We call $A$ \emph{strongly log-concave} if
$A\ord xA$. Indeed, substituting $B=xA$ in \eqref{order} and
replacing $q$ by $q+1$ gives
\[
 a_{p-1}a_{q+1}\leq a_pa_q\qquad(p\leq q).
\]
For sequences with no internal zeros this is equivalent to ordinary
log-concavity, since the successive quotients then decrease weakly
on the positive support. By Section~\ref{moves}, these two notions
therefore coincide for our admissible-word enumerators. Products,
shifts, and reversals of nonzero polynomials with nonnegative
coefficients and interval supports
also have interval supports. We retain the term strong log-concavity
because its formulation as $A\ord xA$ is particularly convenient
for the comparisons below. The zero polynomial satisfies the same
inequalities trivially.

Let us record some of the important properties of the $\ord$ relation. 

\begin{lem}\label{trans}
On nonzero sequences the relation $\ord$ is transitive. If $A\ord B$,
then $B\rev\ord A\rev$. If $A$ is strongly log-concave, then
$x^iA\ord x^jA$ for $i<j$.
\end{lem}
\begin{proof}
Suppose $A\ord B $,  $B \ord C$, and $p<q$. We may assume $a_qc_p>0$.
To cancel $b_p$ we first check that it is positive. Choose $t$
with $b_t>0$. If $t>p$, then $0<b_tc_p\leq b_pc_t$. If $t<p$,
then $0<a_qb_t\leq a_tb_q$, so we can use $q$ in place of $t$
in the preceding argument. Now
\[
 a_qb_pc_p\leq a_pb_qc_p\leq a_pb_pc_q,
\]
and cancellation of $b_p$ proves the claim.

Since $-q<-p$, we have $a_{-p}b_{-q}\leq a_{-q}b_{-p}$, which
says that $B\rev\ord A\rev$. Finally, shifting both sequences by
the same amount preserves \eqref{order}. Shift $A\ord xA$ by
$i,i+1,\ldots,j-1$ and use transitivity. For $A=0$ the result
is immediate.
\end{proof}

We can read \eqref{order} as saying that every two-by-two minor
of the matrix with rows $A,B$ is nonnegative. The following
observation will allow us to compare weighted sums of sequences.
It generalizes the familiar result that the product of two
log-concave polynomials without internal zeros is again
log-concave and has no internal zeros.

\begin{lem}\label{matrix}
Let $M,N$ be nonnegative matrices with ordered index sets, and let us assume that each 
row of $M$ and $N$ has finite support. Assume further
that in each matrix, every row precedes or equals every subsequent
row under the relation $\ord$. Then the same property holds for the
rows of $MN$. 
\end{lem}
\begin{proof}
For rows $a<b$ and columns $p<q$, the corresponding minor of $MN$
is
\begin{equation}\label{cb}
 \sum_{i<j}
 \begin{vmatrix}M_{a,i}&M_{a,j}\\M_{b,i}&M_{b,j}\end{vmatrix}
 \begin{vmatrix}N_{i,p}&N_{i,q}\\N_{j,p}&N_{j,q}\end{vmatrix}.
\end{equation}
This is the two-by-two case of the Cauchy--Binet formula. Indeed,
expand the determinant of the product. The terms with equal
intermediate indices cancel, and combining the terms indexed by
$(i,j)$ and $(j,i)$ gives the displayed summand. Both determinants
are nonnegative by hypothesis.
\end{proof}

In matrix terminology, Lemma~\ref{matrix} is the closure of
nonnegative matrices whose minors of order two are nonnegative
under matrix multiplication. The familiar result on products of
log-concave polynomials without internal zeros is the special case
in which both matrices are Toeplitz matrices: the matrix associated
with a polynomial $A(x)=\sum_s a_sx^s$ has entries $a_{s-i}$ in
row $i$ and column $s$, and multiplication of such matrices
corresponds to multiplication of the associated polynomials.
The more general formulation allows us to compare two different
sequences after multiplication by a common factor, as in the first
assertion of the following corollary. We will also use it in
Section~\ref{length} to compare weighted sums of sequences.

The following consequences of the previous two lemmas are worth stating 
separately. 

\begin{cor}\label{conv}
If $A\ord B$ and $D$ is strongly log-concave, then $AD\ord BD$.
The product of two strongly log-concave polynomials is strongly
log-concave.
\end{cor}
\begin{proof}
Let $M$ have rows $A$ and $B$, and take the Toeplitz matrix
$N_{i,s}=d_{s-i}$, where $D(x)=\sum_s d_sx^s$. Its $i$th row is
$x^iD$, so its rows are ordered by Lemma~\ref{trans}.
Now $(MN)_{1,s}=\sum_i a_i d_{s-i}$ is the coefficient of $x^s$
in $AD$, and the second row similarly gives $BD$.
Lemma~\ref{matrix} gives the first assertion. For the second, take
$B=xA$ to obtain $AD\ord (xA)D=x(AD)$.
\end{proof}

\begin{ex}\label{numex}
Let $A=2+x$, $B=1+2x$, and $D=1+2x+x^2$. We have $A\ord B$
and $D$ is strongly log-concave. To compare the coefficients of
$x$ and $x^2$ in $AD$ and $BD$, we need only columns $0,1$ of
$M$ and rows $0,1$ and columns $1,2$ of $N$. We obtain
\[
 \begin{pmatrix}2&1\\1&2\end{pmatrix}
 \begin{pmatrix}2&1\\1&2\end{pmatrix}
 =\begin{pmatrix}5&4\\4&5\end{pmatrix}.
\]
Indeed, $AD=2+5x+4x^2+x^3$ and $BD=1+4x+5x^2+2x^3$.
The inequality in \eqref{order} for $p=1$ and $q=2$ reads
$4\cdot4\leq5\cdot5$. The difference $25-16=9$ is the product
of the two determinants on the left, as predicted by \eqref{cb}.
\end{ex}

\section{Comparing words of different length}\label{length}
Let $F_r(x)=\sum_{s=0}^{rm} f_s x^s$, where $f_s$ counts
admissible words of length $r$ and sum $s$. We put $f_s=0$
outside this range. Throughout this section, as $r$ varies, we keep both the alphabet
$\{0,1,\ldots,m\}$ and the $m$ pairs of bounds $(L_i,U_i)$ fixed.
Only the length $r$ of the words varies.
We will prove the following two theorems simultaneously, by induction on $m$.

\begin{thm}\label{lengththeorem}
For any fixed alphabet $\{0,1,\ldots,m\}$ and any choice of the bounds
in \eqref{bounds}, we have
\begin{equation}\label{longer}
 F_r\ord F_R\qquad (0\leq r<R).
\end{equation}
\end{thm}

\begin{thm}\label{strongtheorem}
For any fixed alphabet $\{0,1,\ldots,m\}$, any choice of the bounds
in \eqref{bounds}, and any nonnegative integer $r$, we have
\begin{equation}\label{strong}
 F_r\ord xF_r.
\end{equation}
\end{thm}

Theorem~\ref{strongtheorem} is a reformulation of Theorem~\ref{main}.
Theorem~\ref{lengththeorem} lets us compare words of different lengths,
which we shall need when we separate the positive letters of a word from the zeros.
The structure of the simultaneous induction is summarized in the following diagram:
\[
\boxed{\begin{gathered}
\eqref{longer}\text{ and }\eqref{strong}\\
\text{hold for all }h<m
\end{gathered}}
\;\longrightarrow\;
\boxed{\eqref{longer}\text{ holds for }m}
\;\longrightarrow\;
\boxed{\eqref{strong}\text{ holds for }m}.
\]

\medskip
\noindent\textit{Proof of Theorems~\ref{lengththeorem} and \ref{strongtheorem}.}
If $m=0$, then $F_r=1$ for all $r$. At length zero, $F_0$ is
either $0$ or $1$, so \eqref{strong} holds at that length for
every alphabet.

Assume $m\geq1$ and both assertions for smaller alphabets. We first
prove \eqref{longer}. If exactly $j$ entries are positive, choose
their positions, read them in order and subtract one from each.
The word obtained has length $j$ on $\{0,\ldots,m-1\}$, with bounds
$L_{i+1},U_{i+1}$ at threshold $i$. Let $G_j(x)$ count such words of length $j$ on the smaller
alphabet by their sum. Then
\begin{equation}\label{positive}
 F_r(x)=\sum_{j=L_1}^{U_1}\binom rj x^jG_j(x).
\end{equation}
Indeed, the binomial coefficient chooses the positive positions
and $x^j$ restores the unit subtracted at each such position. We
use $\binom rj=0$ for $j>r$.

Let $i<j$. The words counted by $G_i$ and $G_j$ have different lengths. Recall, however, that we are inducting on
$m$, the largest letter of the alphabet. Thus we may assume that
both \eqref{longer} and \eqref{strong} hold for \emph{all word
lengths} on the smaller alphabet $\{0,\ldots,m-1\}$. Moreover,
the words counted by $G_i$ and $G_j$ satisfy the same system of bounds,
namely
\[
 L_{t+1}\leq N_t(w)\leq U_{t+1}\qquad(1\leq t\leq m-1).
\]

We can therefore apply the induction hypothesis for \eqref{longer}
with $r=i$ and $R=j$ to obtain $G_i\ord G_j$. Shifting both
polynomials by $i$ gives $x^iG_i\ord x^iG_j$. On the other hand,
the induction hypothesis for \eqref{strong} tells us that $G_j$ is
strongly log-concave. Hence the last assertion of Lemma~\ref{trans}
gives $x^iG_j\ord x^jG_j$. Combining these comparisons, we obtain
\[
 x^iG_i\ord x^iG_j\ord x^jG_j.
\]
It follows by transitivity that $x^iG_i\ord x^jG_j$ if both
polynomials are nonzero. If either polynomial is zero, the comparison is
automatic.

This is why we prove \eqref{longer} and \eqref{strong} simultaneously.
Knowing that each $G_j$ is strongly log-concave would allow us to
compare two shifts of $G_j$, but would give us no comparison between
$G_i$ and $G_j$ for $i<j$.

We now interpret \eqref{positive} as a matrix product. Use the
indices $L_1\leq j\leq U_1$ and put
\[
 M_{r,j}=\binom rj,\qquad N_{j,s}=[x^s]\,x^jG_j(x).
\]
We have just shown that the rows of $N$ are ordered by $\ord$.
The same holds for $M$. Indeed, if $r<R$ and $i<j\leq r$, then
\[
 \frac{\binom Rj}{\binom rj}
 =\prod_{t=0}^{j-1}\frac{R-t}{r-t}
 \geq \prod_{t=0}^{i-1}\frac{R-t}{r-t}
 =\frac{\binom Ri}{\binom ri}.
\]
If $j>r$, the upper right entry of the minor is zero. By
\eqref{positive}, row $r$ of $MN$ is the coefficient sequence of
$F_r$. Lemma~\ref{matrix} therefore proves \eqref{longer}.
This completes the inductive step for Theorem~\ref{lengththeorem}.
In the next section, we prove the inductive step for Theorem~\ref{strongtheorem},
and in doing so, we may already use Theorem~\ref{lengththeorem} for any
system of bounds on the current alphabet.

\section{Completing our induction proof}\label{blocked}
Fix $r>0$. We may suppose $F_r\ne0$ and cap each $U_i$ at $r$.
Let $b_{i,s}$ count the blocked words of sum $s$ starting with
$i-1$, and put $B_i(x)=\sum_s b_{i,s}x^s$. We will prove
\begin{equation}\label{each}
 F_r\ord B_i\qquad(1\leq i\leq m+1).
\end{equation}
In other words, for each fixed first letter, the fraction of
\emph{all} words at level $s$ that start with that letter and are
blocked increases weakly with $s$.

\begin{ex}
Returning to Example~\ref{small}, the blocked words at level two are
$011$ and $200$. Those at level three are the six permutations
of $012$. Thus
\[
 B_1=x^2+2x^3,\quad B_2=2x^3,\quad B_3=x^2+2x^3,
 \qquad F_3=1+3x+6x^2+6x^3.
\]
For example, the proportion of words starting with zero and blocked
among all words of each sum takes the values $0,0,1/6,1/3$.
\end{ex}

We have to distinguish two cases based on the first letter of our words.
\subsection*{Words starting with the largest letter}
First suppose $i=m+1$. Complement all letters by $a\mapsto m-a$.
Let $E_t$ enumerate words of length $t$ with the resulting bounds
$r-U_{m+1-k},r-L_{m+1-k}$ at threshold $k$, keeping $r$ fixed in
these bounds. A word starting with $m$ now starts with zero.
Deleting that zero changes none of the positive threshold counts.
Complementing all $r$ letters changes the sum $s$ of a word to
$rm-s$. Deleting the initial zero from a complemented word does not
change its sum. Therefore, in both cases, reversal followed by
multiplication by $x^{rm}$ recovers the original sum.
Thus
\[
 F_r=x^{mr}E_r\rev,\qquad B_{m+1}=x^{mr}E_{r-1}\rev.
\]
\begin{ex}
Let $m=3$ and $r=3$, and consider the word $301$, with sum $4$.
Complementing its letters gives $032$, with sum $5=9-4$.
Deleting the initial zero gives $32$, still with sum $5$.
In both cases, reversal changes the exponent $5$ to $-5$, and
multiplication by $x^{rm}=x^9$ gives $x^{9-5}=x^4$, as desired.
\end{ex}

The complemented bounds are the same for both lengths, so
\eqref{longer} gives $E_{r-1}\ord E_r$. Reversing both sequences
gives $E_r\rev\ord E_{r-1}\rev$ by Lemma~\ref{trans}. Multiplying
both sides by $x^{mr}$ preserves this comparison since it shifts
both sequences equally. Thus $F_r\ord B_{m+1}$, proving
\eqref{each} for $i=m+1$. 

 This separate
case is important since the alphabet has not decreased in size, so we could
not use the induction hypothesis.

\subsection*{The other first letters}
Now let $1\leq i\leq m$, and suppose $B_i$ is nonzero.
Put $j=U_i$. Increasing the first entry from $i-1$ to $i$ changes
only $N_i$, so a word starting with $i-1$ is blocked precisely when
$N_i=j$. In particular $j\leq r-1$.

Now we are going to split our words into two parts.
Let \(H_h(x)\) be the generating polynomial of all admissible words of length \(r\) with \(N_i(w)=h\), counted by the sum of their entries, where \(L_i\leq h\leq j\).
 Call the entries at least $i$ large and the other
entries small. Read each group in its original order, replacing
\[
 a\longmapsto a-i\quad\text{for large entries},\qquad
 a\longmapsto i-1-a\quad\text{for small entries}.
\]
The transformed large and small subwords are counted by
$P_h$ and $Q_{r-h}$, respectively. Here $P_t$ and $Q_t$ enumerate
words of length $t$ by sum, with the following alphabets and bounds.
\[
\begin{array}{c|c|c}
 &\text{alphabet}&\text{bounds at positive threshold }k\\ \hline
 P_t&\{0,\ldots,m-i\}& L_{i+k},\ U_{i+k}\\
 Q_t&\{0,\ldots,i-1\}& r-U_{i-k},\ r-L_{i-k}
\end{array}
\]
Indeed, the entries counted at threshold $k$ in the second word
are exactly the original entries strictly less than $i-k$.
Thresholds above $i$ involve only the large subword, while those
below $i$ can be checked on the small subword alone. The condition
at $i$ has already been met by the choice of $h$. Thus we may
choose the two transformed words independently, and the bounds
in the table are independent of $h$.

Let $v$ and $u$ be the sums of the transformed large and small
subwords, respectively. To recover each large entry we add $i$,
so the original large entries have sum $ih+v$. To recover each
small entry we subtract its transformed value from $i-1$, so the
original small entries have sum $(i-1)(r-h)-u$. Thus a term $x^u$
in $Q_{r-h}(x)$ contributes a factor $x^{-u}$ after reversal.
Since we can choose the two subwords independently, we multiply
their generating polynomials and choose the $h$ large positions.
We obtain
\begin{equation}\label{H}
\begin{aligned}
 H_h(x)&=\binom rh x^{ih}P_h(x)\,x^{(i-1)(r-h)}Q_{r-h}(x^{-1})\\
 &=\binom rh x^{ih+(i-1)(r-h)}P_h(x)Q_{r-h}(x^{-1})\\
 &=\binom rh x^{r(i-1)+h}P_h(x)Q_{r-h}(x^{-1}).
\end{aligned}
\end{equation}

Now suppose that the word starts with $i-1$ and is blocked.
Then $h=j=U_i$, since increasing the first entry increases only
$N_i$. The first small entry becomes zero under our transformation.
Deleting this zero leaves the sum and all positive threshold counts
unchanged. Conversely, we may insert an initial zero in any word
counted by $Q_{r-j-1}$. Hence the remaining small entries contribute
$x^{(i-1)(r-j-1)}Q_{r-j-1}(x^{-1})$. The original first entry
contributes a separate factor $x^{i-1}$, and we choose the $j$
large positions among the last $r-1$ positions. Thus
\begin{equation}\label{B}
\begin{aligned}
 B_i(x)&=\binom{r-1}j x^{ij}P_j(x)\,x^{i-1}x^{(i-1)(r-j-1)}Q_{r-j-1}(x^{-1})\\
 &=\binom{r-1}j x^{ij+(i-1)(r-j)}P_j(x)Q_{r-j-1}(x^{-1})\\
 &=\binom{r-1}j x^{r(i-1)+j}P_j(x)Q_{r-j-1}(x^{-1}).
\end{aligned}
\end{equation}

\begin{ex}
Take the parking function $415132$ with one subtracted from each
entry, giving $304021$. Here $r=6$, $m=5$, and the original bounds
are $L_k=0$ and $U_k=6-k$ for $1\leq k\leq5$.
For $i=3$ we have $h=2$, since the large subword is $34$ and the
small subword is $0021$. The transformed words are $01$ and $2201$,
of lengths two and four and sums one and five, respectively.

Both transformed alphabets are $\{0,1,2\}$. The bounds for $P_t$
are $0\leq N_1\leq2$ and $0\leq N_2\leq1$, while those for $Q_t$
are $2\leq N_1\leq6$ and $1\leq N_2\leq6$.
Thus $P_2$ counts all two-letter words except $22$, giving
\[
 P_2(x)=(1+x+x^2)^2-x^4=1+2x+3x^2+2x^3.
\]
To compute $Q_4$, let $a$ and $b$ be the numbers of ones and twos,
respectively. We require $b\geq1$ and $2\leq a+b\leq4$. Hence
\begin{align*}
 Q_4(x)&=\sum_{\substack{a\geq0,\ b\geq1\\2\leq a+b\leq4}}
 \frac{4!}{a!b!(4-a-b)!}x^{a+2b}\\
 &=12x^3+18x^4+16x^5+10x^6+4x^7+x^8.
\end{align*}
Formula \eqref{H} now gives
\[
 H_2(x)=15x^{14}P_2(x)Q_4(x^{-1}).
\]
Our particular word contributes to the coefficient of $x^{14+1-5}=x^{10}$,
as expected.
\end{ex}

\begin{ex}
For an example of \eqref{B}, keep $r=6$, $m=5$, $i=3$, and the
same bounds, and consider $234500$. This word is blocked since
$j=U_3=3$ and there are already three entries at least $3$.
Here $h=j=3$. The large and small subwords are $345$ and $200$,
and their transformed words are $012$ and $022$, respectively.
We delete the initial zero of $022$, retaining $22$ and the large
positions $\{2,3,4\}$ along with $012$.

The bounds defining $P_t$ and $Q_t$ are unchanged from the preceding
example. The admissible words counted by $P_3$ are the rearrangements
of $000$, $001$, $002$, $011$, and $012$, giving
\[
 P_3(x)=1+3x+6x^2+6x^3.
\]
Since $r-j-1=2$, we need $Q_2$. Its admissible words are $12$, $21$,
and $22$, so $Q_2(x)=2x^3+x^4$. Formula \eqref{B} gives
\begin{align*}
 B_3(x)&=10x^{15}P_3(x)Q_2(x^{-1})\\
 &=10x^{11}+50x^{12}+120x^{13}+180x^{14}+120x^{15}.
\end{align*}
Our particular word contributes to the coefficient of $x^{15+3-4}=x^{14}$.

These two examples illustrate the comparisons $P_2\ord P_3$ and
$Q_2\ord Q_4$ used below. In each comparison the alphabet and bounds
are fixed, and only the length of the words varies.
\end{ex}

\subsection*{Comparing the two enumerators}
Take $h$ with $H_h\ne0$. Both transformed alphabets are smaller
than the original one. Since $h\leq j$ and $r-j-1<r-h$, the
induction hypothesis for \eqref{longer} gives
\[
 P_h\ord P_j,\qquad Q_{r-j-1}\ord Q_{r-h}.
\]
Reversing the second comparison gives
$Q_{r-h}\rev\ord Q_{r-j-1}\rev$. All four polynomials are strongly
log-concave by \eqref{strong} on the smaller alphabets, and reversal
preserves strong log-concavity by reversing the indices in its
defining inequality. Indeed, if $A\ord xA$, then Lemma~\ref{trans}
gives $x^{-1}A\rev=(xA)\rev\ord A\rev$. Shifting both sides one
place to the right gives $A\rev\ord xA\rev$, as desired.
Applying Corollary~\ref{conv} twice gives
\[
 P_hQ_{r-h}\rev\ord P_jQ_{r-h}\rev\ord P_jQ_{r-j-1}\rev.
\]
For $h=j$ the first comparison is equality. The middle product is nonzero since $H_h$ and $B_i$ are nonzero.
The last product is strongly log-concave, so by Lemma~\ref{trans}
we may shift it a further $j-h$ places to the right. Shifting
both sides by $r(i-1)+h$ now gives the powers of $x$ in
\eqref{H} and \eqref{B}. Multiplying either sequence by a positive
constant preserves \eqref{order}, so the binomial factors give
$H_h\ord B_i$.

Finally, $F_r=\sum_{h=L_i}^j H_h$. Since the inequality
\eqref{order} is linear in either sequence when the other is fixed,
summing over $h$ gives
\begin{equation*}\tag{\ref{each}}
 F_r\ord B_i\qquad(1\leq i\leq m+1).
\end{equation*}
Summing these comparisons over $i$ gives $F_r\ord\sum_i B_i$.
Since $b_s=\sum_i b_{i,s}$, this is exactly
\begin{equation*}\tag{\ref{block}}
 b_p f_q\leq f_p b_q\qquad(p<q).
\end{equation*}

We now recall how this inequality yields strong log-concavity.
On the nonempty levels, dividing by $f_pf_q$ shows that
$b_s/f_s$ increases weakly with $s$, so
$u_s/f_s=1-b_s/f_s$ decreases weakly. Since we have proved
\eqref{block} for every system of bounds on the current alphabet,
we may also apply it to the complemented words, whose bounds at
$i$ are $r-U_{m+1-i}$ and $r-L_{m+1-i}$ (after truncating the
upper bounds at $r$). Complementation reverses the sums and
interchanges increases and decreases of the first entry. It follows
that $d_s/f_s$ increases weakly with $s$. By the identity
$u_s=d_{s+1}$ from \eqref{bij}, for consecutive nonempty levels we have
\[
 \frac{f_{s+1}}{f_s}=\frac{u_s/f_s}{d_{s+1}/f_{s+1}}.
\]
The numerator decreases weakly and the denominator is positive
and increases weakly. Hence the successive quotients
$f_{s+1}/f_s$ decrease weakly. Since the nonempty levels form an
interval, this gives $f_{p-1}f_{q+1}\leq f_pf_q$ for all $p\leq q$,
which is precisely \eqref{strong}. This completes
the induction and the proof of Theorems~\ref{lengththeorem} and
\ref{strongtheorem}, and hence of Theorems~\ref{main} and~\ref{two}.

\section{Further directions}
Can we give a direct combinatorial proof of Theorem~\ref{two}?
Let $\mathcal P_k$ be the set of $(\ell,u)$-parking functions of sum
$k$. We would like to construct an explicit injection
\[
 \mathcal P_{p-1}\times\mathcal P_{q+1}
 \longrightarrow \mathcal P_p\times\mathcal P_q\qquad(p\leq q).
\]
Even the case $p=q$ would give a direct proof of log-concavity.

\begin{center} {\bf Acknowledgment} \end{center}
I am grateful to Catherine Huafei Yan for pointing me in the
direction of $u$-parking functions and for bringing to my
attention the paper \cite{KSY}, which was of crucial importance
in this regard.

\end{document}